\documentclass[11pt,a4paper]{article}

\usepackage[utf8]{inputenc}
\usepackage[T1]{fontenc}
\usepackage{lmodern}
\usepackage{amsmath,amssymb,amsthm}
\usepackage{microtype}
\usepackage{booktabs,tabularx}
\usepackage{enumitem}
\usepackage{xcolor}
\usepackage{listings}
\usepackage[hidelinks]{hyperref}
\usepackage{url}

\newcommand{\code}[1]{\texttt{#1}}
\newcommand{\vv}{\mathbf{v}}
\newcommand{\vw}{\mathbf{w}}
\newcommand{\vx}{\mathbf{x}}
\newcommand{\vzero}{\mathbf{0}}

\usepackage[framemethod=default]{mdframed}
\newenvironment{settleoutput}{\begin{mdframed}[linewidth=0.3pt,linecolor=black!30,leftmargin=1em,rightmargin=1em,innerleftmargin=0.6em,innerrightmargin=0.6em,innertopmargin=0.6em,innerbottommargin=0.6em,skipabove=0.8em,skipbelow=0.8em]\small\setlength{\parindent}{0pt}\setlength{\parskip}{0.3em}}{\end{mdframed}}

\title{The Settle proof assistant: we can formalise every lecture}
\author{Alexei Vernitski\\University of Essex}
\date{}

\begin{document}
\maketitle

\begin{abstract}
Settle is a new proof assistant designed to be suitable for writing mathematics lectures. Its input uses Python, one of the most popular coding languages. Its output is a usual mathematical text (rendered using \LaTeX). The text in the output is generated in parallel with the proof being checked; that is, what the students see is exactly what was checked. Apart from being user-friendly, Settle is also powerful, and this is what we test in this paper. We present case studies including sample lectures on vector spaces and a term's worth of lectures proving both versions of Menger's theorem from the definitions of graphs and paths, in about 3,200 checked steps.
\end{abstract}


\section{Introduction}

\emph{``This lecture is formalised, and what is formalised is this lecture.''} Settle, a proof assistant for mathematics lectures, lets a lecturer make this promise to the students. The lecture slides the students see are not a separate text written alongside a formal proof: they are generated from the formal proof, line by line, so the two correspond one to one. With other tools, a formal proof is usually accompanied by a second text written for people, such as a paper written before the formalisation or a text produced from the formal proof by generative AI, and keeping the two in agreement is left to their authors. Section~\ref{sec:workflows} discusses these two workflows and contrasts them with Settle's. Where a proof assistant typesets the formal text itself, as Isabelle can, the result is written in the language of the proof assistant rather than as an ordinary lecture.

Mathematicians have refined their notation over centuries, and the designers of programming languages have spent some seventy years seeking languages that people can read and write easily. Settle builds on both: its input is Python, a language designed for readability, and its output is a mathematical text in the usual notation, written in \LaTeX.

As the author considered what kind of proof assistant might be useful in teaching a lecture, the priorities seemed to be readable code producing a readable proof of a single result. In other words, Settle has three aims:
\begin{itemize}
\item \textbf{Clear style.} The input is a short Python program in which each command states one step, much as it would be written on the board. When we read or write this code, it should be ``pythonic'', in the sense of the Zen of Python~\cite{peters}: beautiful is better than ugly, explicit is better than implicit, simple is better than complex, complex is better than complicated, and readability counts. In Settle, rules are ordinary functions, statements are ordinary function calls, and there is nothing to learn beyond Python and a handful of Settle functions.
\item \textbf{Clear output.} The result is a page in which every step names the lines it uses and the reason it follows. It is a usual mathematical text, readable at once by any mathematician, with no learning curve at all: no proof-assistant syntax, only numbered sentences and formulas. Settle writes the text in \LaTeX, the standard of mathematical writing, namely as a \LaTeX{} document, ready to compile and include in lecture notes; or as Beamer slides, revealing one step at a time; or as a web page, typeset by MathJax.
\item \textbf{Clear focus.} The lecturer decides which facts are taken as given, by adding them to the PE kit, and which are proved by Settle. This choice sets the level and the content of the lecture. One of the case studies in this paper, Menger's theorem from graph theory (Section~\ref{sec:menger}), shows the range: with the graph lemmas added to the PE kit as given, the core of the proof, a short induction due to Göring~\cite{goring}, takes about 140 checked steps; with the lemmas proved from the definition of a path, the whole development takes about 3,200. Either way, the focus is on the content and structure of a lecture or a series of lectures, not on building a library for research.
\end{itemize}

We present Settle through three case studies of increasing size: solving a $2\times 2$ sudoku (Section~\ref{sec:sudoku}), two lectures on vector spaces (Section~\ref{sec:vector}), and a substantial test, Menger's theorem in both its vertex and its edge version, proved from the definitions of graphs and paths (Section~\ref{sec:menger}). Between the first two, Section~\ref{sec:crash} gives a crash course in Settle's commands. Section~\ref{sec:workflows} compares Settle's workflow with common ways of producing checked mathematics, and Section~\ref{sec:related} discusses related work. The code of Settle and of all the proofs is available separately (see Code availability).

\section{Settle in a nutshell: a \texorpdfstring{$2\times 2$}{2x2} sudoku}\label{sec:sudoku}

In our first case study, the complete Settle input for solving a $2\times 2$ sudoku is under 50 lines of Python, and it already shows every basic idea. The puzzle is to fill a $2\times 2$ grid with the digits 1 and 2 so that no digit repeats in a row or a column, given that the top-left cell contains~1.

\subsection*{Mathematical expressions}

Everything Settle reasons about is a \emph{mathematical expression} (ME): a tree with a root \code{r}, a list of branches \code{b}, and an output \code{o}, written in \LaTeX. Atoms are MEs without branches. For the sudoku we need two digits, which also serve as row and column numbers, and two kinds of statement: that a cell contains a digit, and that it does not. We write $x_{ij}$ for the digit in row $i$, column $j$.

\begin{lstlisting}
from settle import *

one = me(r = '1', o = '$1$')
two = me(r = '2', o = '$2$')

def cell(i, j, d):       # the cell in row i, column j contains d
    return me(r = 'cell', b = [i, j, d], o = '$x_{$' + i.o + j.o + '$}=$' + d.o)

def not_cell(i, j, d):   # the cell in row i, column j does not contain d
    return me(r = 'not_cell', b = [i, j, d], o = '$x_{$' + i.o + j.o + '$}\\neq $' + d.o)
\end{lstlisting}

Settle compares MEs by their roots and branches only; the output plays no part in the comparison.

\subsection*{Proof elements}

A rule of inference is a \emph{proof element} (PE): a Python function whose last argument \code{t} is the statement to be proved and whose other arguments are premises. A PE returns a string, the reason, if \code{t} follows from the premises, and nothing otherwise. PEs are written by pattern matching. \code{mm()} creates a placeholder, a \emph{meta-ME}; \code{match(s, pattern)} checks that \code{s} has the shape of \code{pattern} and binds the placeholders, so that a later occurrence of a bound placeholder must match the same ME. Throughout this paper, a rule means a rule of inference, and in Settle every rule is implemented as a PE, or as a few PEs generated together. Three PEs encode the sudoku:

\begin{lstlisting}
def pe_row(s, t):        # a digit occurs at most once in a row
    i, j, j2, d = mm(), mm(), mm(), mm()
    if not match(s, cell(i, j, d)): return
    if match(t, not_cell(i, j2, d)) and j2.r != j.r:
        return 'because ' + d.o + ' already occurs in row ' + i.o

def pe_column(s, t):     # a digit occurs at most once in a column
    i, i2, j, d = mm(), mm(), mm(), mm()
    if not match(s, cell(i, j, d)): return
    if match(t, not_cell(i2, j, d)) and i2.r != i.r:
        return 'because ' + d.o + ' already occurs in column ' + j.o

def pe_only_digit_left(s, t):   # with two digits: a cell that cannot
    i, j, d, d2 = mm(), mm(), mm(), mm()  # contain one contains the other
    if not match(s, not_cell(i, j, d2)): return
    if match(t, cell(i, j, d)) and d.r != d2.r:
        return 'because ' + d.o + ' is the only digit left for this cell'
\end{lstlisting}

\subsection*{Assuming and proving}

\code{pekit} adds a PE to the \emph{PE kit}, the set of rules that Settle may use, \code{mekit} adds an assumption, and \code{prove} asks Settle to prove a statement. To prove a statement, Settle tries each PE in the PE kit with every combination of known statements as premises, and records the first that succeeds. With \code{explain = True} the line shows the reason.

\begin{lstlisting}
for pe in [pe_row, pe_column, pe_only_digit_left]:
    pekit(pe)

mekit(cell(one, one, one))
prove(not_cell(one, two, one), explain = True)
prove(cell(one, two, two), explain = True)
prove(not_cell(two, one, one), explain = True)
prove(cell(two, one, two), explain = True)
prove(not_cell(two, two, two), explain = True)
prove(cell(two, two, one), explain = True)
html(file = 'sudoku')
tex(file = 'sudoku')
\end{lstlisting}

Settle's output is shown below. The call \code{html} writes it as a web page, typeset by MathJax, and the call \code{tex} writes the same text as a \LaTeX{} document.

\begin{settleoutput}
1. Assume that $x_{11}=1$.

2. From 1 it follows that $x_{12}\neq 1$, because $1$ already occurs in row $1$.

3. From 2 it follows that $x_{12}=2$, because $2$ is the only digit left for this cell.

4. From 1 it follows that $x_{21}\neq 1$, because $1$ already occurs in column $1$.

5. From 4 it follows that $x_{21}=2$, because $2$ is the only digit left for this cell.

6. From 5 it follows that $x_{22}\neq 2$, because $2$ already occurs in row $2$.

7. From 6 it follows that $x_{22}=1$, because $1$ is the only digit left for this cell.

Settled on 30 November 2026.
\end{settleoutput}

Settle found by itself which earlier line each step uses. A step that does not follow, such as $x_{22}=2$, is reported as ``I cannot prove that $x_{22}=2$'', and the page then ends with ``It remains unsettled''.

\subsection*{Three design choices}

The sudoku shows the three choices on which Settle is built.
\begin{enumerate}
\item \textbf{The lecturer supplies the rules.} The three PEs above are all that Settle knows about sudokus. Settle has no built-in logic beyond applying the rules it is given: axioms, definitions and the theorems proved so far all become rules in the same way.
\item \textbf{The lecturer writes every step.} The input states each of the steps in lines 2--7 of the output. Settle searches only within a single step: for each stated step, it looks for one rule and earlier lines from which the step follows by that rule. It does not search for a proof made of several steps. Both the input and the output are therefore sequences of statements, each proved in turn, as in a usual mathematical text.
\item \textbf{The output is the proof.} The output presented above was not written separately from the verification process: each line was produced when the corresponding step in the input was checked, and the output says which lines each step uses and why it follows. Output ends with ``Settled'' only if every step was successfully checked.
\end{enumerate}

\section{A crash course in Settle}\label{sec:crash}

This section introduces every command that appears in the code of our case studies, so that a reader can follow that code in detail. Section~\ref{sec:sudoku} introduced MEs, PEs, \code{match}, \code{pekit}, \code{mekit}, \code{prove}, \code{html} and \code{tex}; here we complete the picture.

The author had three goals when designing the syntax of Settle's input: readable code, short code and error-free code. Settle's commands and the recommended style strike a delicate balance between these priorities.

\subsection{The shape of a lecture file}

A lecture is a Python script. It imports Settle, the kit files it needs and the statements of its theorems, writes its text with \code{say}, fills the PE kit, proves its theorems, and writes its output. For example, here are the beginning and the end of the first of the nine lectures on Menger's theorem described in Section~\ref{sec:menger}:

\begin{lstlisting}
from settle import *
from settle_theorems import *
from pe_kit_logic import *
from pe_kit_graphs import *
from theorems_menger import *

say('<b>Menger I: separators and disjoint paths</b>')
pekit_logic()
pekit_graph_definitions()
...                         # the proofs
html(file = 'lecture_menger_1')
tex(file = 'lecture_menger_1')
\end{lstlisting}

\code{say(text)} adds a paragraph of free text, such as a heading, a definition or a remark; it may contain mathematics between \code{\$} signs. A \emph{kit file} contains the PEs for a subject, and usually offers a function, such as \code{pekit\_logic()}, that adds them all to the PE kit at once.

\subsection{Statements: the notation table}

In the sudoku, each ME was given its output by hand. In larger developments, the form of the output of each operation and relation is declared once, in a \emph{notation table}: a template, a precedence, and, for each branch, the least precedence that the branch may have without brackets. \code{operation} then gives a constructor that computes outputs from the table:

\begin{lstlisting}
notation('sep', '{0} separates {2} from {3} in {1}', 40, [0, 0, 0, 0])
notation('contract', '{0}$/${1}', 70, [71, 71])
sep, contract = operation('sep'), operation('contract')
\end{lstlisting}

In a template, \code{\{0\}}, \code{\{1\}}, \dots{} stand for the outputs of the branches. Thus \code{sep(X, contract(G, e), A, B)} has the output \code{\$X\$ separates \$A\$ from \$B\$ in \$G/e\$}, which appears as ``$X$ separates $A$ from $B$ in $G/e$''. Brackets are inserted where the precedences require them: for example, \code{union(diff(A, B), C)} has the output $(A\setminus B)\cup C$. As a result, statements that Settle builds itself, for instance by substituting a term for a variable, receive correct outputs.

\subsection{Rules}

A rule is written as a PE, as in Section~\ref{sec:sudoku}. Its return value tells Settle's search what to do:
\begin{itemize}
\item a string: the target follows, and the string is the reason;
\item nothing: this choice of premises does not work;
\item an integer $i$: premise number $i$, counting from $0$, cannot work together with the premises before it, so Settle moves on to the next choice of that premise;
\item $-1$: no choice of premises can help, because the target itself does not have the form the rule concludes, so Settle stops trying this PE for this target.
\end{itemize}
The integers only make the search faster; they never change which steps are accepted. But they must be correctly chosen: a PE may return $i$ only when the failure depends on premises $0$ to $i$ alone.

Three shorthands generate PEs, so that most rules need not be written as PEs by hand: rewrite rules, inference rules and definitions. The first two are given by patterns built from fresh meta-MEs.

A \emph{rewrite rule} states an equation as a pair of patterns, left side and right side. \code{pekit\_equal(rule, because)} adds PEs that apply it in either direction, to any subexpression:

\begin{lstlisting}
def A2():
    x = mm(); y = mm(); z = mm()
    return vadd(vadd(x, y), z), vadd(x, vadd(y, z))

pekit_equal(A2, 'because vector addition is associative (A2)')
\end{lstlisting}

An \emph{inference rule} states premises and a conclusion. \code{pekit\_inference(\allowbreak rule, because)} adds a PE that proves the conclusion from the premises:

\begin{lstlisting}
def subset_member():
    s, t, a = mm(), mm(), mm()
    return [subset(s, t), elem(a, s)], elem(a, t)

pekit_inference(subset_member, 'by the definition of a subset')
\end{lstlisting}

A \emph{definition} states a notion and its meaning. \code{pekit\_definition\_of(\allowbreak notion, arity, meaning, name)} adds PEs that unfold the notion into its meaning and fold it back:

\begin{lstlisting}
def member_of_V(a, p):   # a is a vertex of the path p
    return elem(a, att(V_, p))

def vertex_of(a, p):     # a = p_i for some i <= l(p)
    [i] = fresh_indices(a, p)
    return exists(i, conj(leq(i, length(p)), equal(a, at(p, i))))

pekit_definition_of(member_of_V, 2, vertex_of, '$V(P)$')
\end{lstlisting}

Here the notion and its meaning are functions of the arguments rather than patterns, so that \code{fresh\_indices} can choose a bound variable $i$ that does not occur in \code{a} or \code{p}. A step that unfolds or folds this definition reads ``by the definition of $V(P)$''.

\subsection{Steps}

\code{mekit(s)} assumes $s$; with \code{known = True} the line reads ``Recall that'', for a fact the audience already accepts, which is then not listed among the assumptions.

\code{prove(t)} proves $t$, with these options:
\begin{itemize}
\item \code{explain = True} shows the reason, that is, which PEs were used;
\item \code{recap = True} adds a summary of the assumptions the result depends on;
\item \code{show = False} makes a \emph{hidden step}, that is, the step is proved, but the corresponding write-up is not included in the output, in order to keep the output reasonably short. A later step that depends on a hidden step cites the lines the hidden step came from and inherits its reason;
\item \code{by = rule} instructs Settle to deduce the step only using this rule, theorem or PE, as in ``by (A2)'', instead of searching through all rules (in case the lecturer thinks this is the best way to prove this step);
\item \code{using = [s1, s2, \dots]} makes exactly these known statements the premises.
\end{itemize}

\code{chain(start, t1, t2, \dots)} proves $\mathit{start} = t_1$, then $\mathit{start} = t_2$, and so on, and shows the result as one numbered chain with a reason on each line; a link may name its rule, as in \code{(t2, A2)}. The Settle output in Section~\ref{sec:vector} presents an example of using \code{chain}.

\subsection{Theorems}

A theorem is stated once, in a \emph{theorem file}: a Python file, such as \code{theorems\_lecture\_1.py}, that holds the statements of a lecture's theorems but not their proofs. The lecture that proves a theorem and every later lecture that uses it import its statement from this file, so all of them refer to the same statement:

\begin{lstlisting}
uniqueness_of_inverses = theorem(
    name = 'Theorem 2', lecture = 'Lecture 1',
    title = 'uniqueness of additive inverses',
    variables = [v, w],
    hypotheses = lambda v, w: [equal(vadd(v, w), zero_vector)],
    conclusion = lambda v, w: equal(w, neg(v)),
    text = 'If $\\mathbf{v}+\\mathbf{w}=\\mathbf{0}$, then $\\mathbf{w}=-\\mathbf{v}$.',
    because = 'additive inverses are unique')
\end{lstlisting}

A lecture proves it between \code{begin\_proof(theorem)} and \code{end\_proof()}. \code{begin\_proof} writes the theorem's name and statement into the output, assumes the hypotheses and returns the variables. \code{end\_proof} proves the conclusion if it is not yet proved, checks that it depends on no assumption other than the hypotheses, writes a \emph{certificate} for the theorem into the file \code{settled\_theorems.json}, and adds the theorem to the PE kit. If a later lecture needs to refer to the theorem, it calls \code{use(theorem)}. This checks the certificate, writes ``From Lecture~1 we use Theorem~2 (uniqueness of additive inverses): \dots'' into the output, and adds the theorem to the PE kit, so that later steps can be deduced from it. If the certificate is missing, or if the statement, Settle's core or any kit file has changed since the theorem was proved, \code{use} writes a warning instead, and the output ends with ``It remains unsettled''.

\subsection{Logic}

Connectives and quantifiers are MEs: \code{implies}, \code{conj}, \code{disj}, \code{lnot}, \code{forall}, \code{exists}, and \code{falsum} for a contradiction. The rules of inference for them, such as modus ponens, proof by cases and proof by contradiction, are PEs, added by \code{pekit\_logic()}. Two rules work differently, because they end an argument that began with a temporary assumption (in logic, this is known as \emph{discharging} the assumption). Settle writes such an argument as a \emph{block}: a part of the proof that opens with \code{suppose} or \code{let} and closes with \code{therefore}, like an indented sub-argument in a written proof.
\begin{itemize}
\item \code{suppose(a)} \dots{} \code{therefore(implies(a, b))} proves $a \Rightarrow b$ by supposing $a$ and deducing $b$;
\item \code{let(x)} \dots{} \code{therefore(forall(x, p))} proves $\forall x\, p$ by letting $x$ be arbitrary and deducing $p$.
\end{itemize}
\code{therefore} checks that the conclusion no longer rests on the assumption $a$, or on any assumption about $x$. Blocks can be nested, and statements proved inside a block are forgotten when it closes. Statements that differ only in the names of bound variables are treated as the same. Here is a complete proof by induction, from a short lecture on the natural numbers included with Settle. Addition is defined by $a+0=a$ and $a+S(b)=S(a+b)$, where $S$ is the successor function, and the theorem is that $0+n=n$ for every $n$:

\begin{lstlisting}
begin_proof(zero_plus, 'By induction on $n$.')
prove(equal(plus(zero, zero), zero), explain = True)
let(n)
suppose(equal(plus(zero, n), n))
prove(equal(plus(zero, succ(n)), succ(plus(zero, n))), explain = True)
prove(equal(plus(zero, succ(n)), succ(n)), explain = True)
therefore(implies(equal(plus(zero, n), n), equal(plus(zero, succ(n)), succ(n))))
therefore(forall(n, implies(equal(plus(zero, n), n), equal(plus(zero, succ(n)), succ(n)))))
end_proof()
\end{lstlisting}

Settle's output for this proof is as follows; \code{end\_proof} proves the conclusion in line~7 by the principle of induction, which this lecture adds to the PE kit.

\begin{settleoutput}
\textbf{Theorem 1}. For every natural number $n$, $0+n=n$.

\emph{Proof.} By induction on $n$.

1. It is obvious that $0+0=0$, because $a+0=a$ (definition of $+$).

Let $n$ be arbitrary.

2. Assume that $0+n=n$.

3. It is obvious that $0+S(n)=S(0+n)$, because $a+S(b)=S(a+b)$ (definition of $+$).

4. From 2 and 3 it follows that $0+S(n)=S(n)$, because $0+n$ can be replaced by $n$.

5. From 2--4 it follows that $0+n=n\;\Rightarrow\;0+S(n)=S(n)$, because assuming $0+n=n$ we proved $0+S(n)=S(n)$.

6. From 2--5 it follows that $\forall n\,(0+n=n\;\Rightarrow\;0+S(n)=S(n))$, because $n$ was arbitrary.

7. From 1 and 6 it follows that $\forall n\,(0+n=n)$, because of the principle of induction.

To summarise, we proved that $\forall n\,(0+n=n)$. $\square$
\end{settleoutput}

\subsection{Helpers}

Writing a proof out in full often means typing long MEs that follow mechanically from earlier ones, such as an instance of a universal statement or one part of a conjunction. To save this typing, the file \code{settle\_steps.py} provides \emph{helpers}: short Python functions that construct such an ME from the earlier ones and the notation table, and then call \code{prove} on it, exactly as if the author had typed it. \code{hidden(t)} and \code{shown(t)} prove $t$ as a hidden or a shown step. \code{instance(s, t1, \dots)} constructs an instance of a universal statement $s$, and \code{apply\_at(s, t1, \dots)} proves the conclusion of an instance of $\forall x\,(\mathit{premise} \Rightarrow \mathit{conclusion})$. \code{split(s)} proves all the parts of a known conjunction, and \code{assemble(parts)} proves their conjunction. \code{from\_exists(s, x, body, goal)} takes $x$ with the property stated by a known $\exists$-statement $s$, calls \code{body} to prove \code{goal}, and concludes \code{goal}. The helpers need not be trusted, because Settle checks every step that a helper proposes in the same way as a step typed by hand.

\subsection{Arithmetic}

Steps of linear arithmetic over the natural numbers are checked by a small procedure, \code{pe\_arith}, used as \code{prove(t, by = pe\_arith, using = [s1, s2, \dots])}; the line reads ``by arithmetic''. The procedure adds the negation of $t$ to the premises and shows, by Fourier--Motzkin elimination, that the result has no solution in non-negative rationals. A premise $\neg(a \le b)$ is first strengthened to $b + 1 \le a$, which is valid for integers, so the procedure is sound, though incomplete. The lectures on Menger's theorem (Section~\ref{sec:menger}) wrap it in a short function \code{arith(t, s1, s2, \dots)}.

\subsection{Output}

\code{html(file)} writes the lecture as a web page, typeset by MathJax, and opens it; with \code{slide = True} it writes a version that reveals one step per click. \code{tex(file)} writes the same text as a \LaTeX{} document, and \code{beamer(file, title)} as Beamer slides, on which the lines of a slide appear one at a time. Each theorem starts a new slide, titled with its name; \code{slide(title)} starts one anywhere else, and a slide that would overflow is continued on the next.

\section{Two lectures: first consequences of the vector space axioms}\label{sec:vector}

Our second case study is two lectures on the elementary consequences of the axioms of a vector space, as they might be taught in a first course on linear algebra. They prove 12 theorems in 52 checked steps, written as about 150 lines of Python.

Lecture~1 states the eight axioms (A1)--(D2) and a few facts about the field of scalars as rewrite rules, and proves eight theorems: the zero vector and additive inverses are unique, $u + u = u$ implies $u = 0$, $0\vv = \vzero$, $\lambda\vzero = \vzero$, $(-1)\vv = -\vv$, $(-\lambda)\vv = -(\lambda\vv)$, and $-(-\vv) = \vv$. Lecture~2 proves four more theorems, among them the cancellation law. Each theorem is stated once in a theorem file and proved between \code{begin\_proof} and \code{end\_proof}. We show the proof of uniqueness of additive inverses because it is typical of these lectures: most of their proofs are short sequences of equalities, each justified by an axiom. Here the sequence is written as a single chain, each link naming the axiom it uses:

\begin{lstlisting}
v, w = begin_proof(uniqueness_of_inverses)
chain(w,
      (vadd(w, zero_vector), A3),
      (vadd(w, vadd(v, neg(v))), A4),
      (vadd(vadd(w, v), neg(v)), A2),
      (vadd(vadd(v, w), neg(v)), A1),
      vadd(zero_vector, neg(v)),
      (vadd(neg(v), zero_vector), A1),
      (neg(v), A3))
end_proof()
\end{lstlisting}

Settle's output for this proof is as follows.

\begin{settleoutput}
\textbf{Theorem 2} (uniqueness of additive inverses). If $\vv+\vw=\vzero$, then $\vw=-\vv$.

\emph{Proof.} 5. Assume that $\vv+\vw=\vzero$.

6. $\vw=\vw+\vzero$, because $\vzero$ is the zero vector (A3)\\
\phantom{6. }$=\vw+(\vv+(-\vv))$, because every vector has an additive inverse (A4)\\
\phantom{6. }$=(\vw+\vv)+(-\vv)$, because vector addition is associative (A2)\\
\phantom{6. }$=(\vv+\vw)+(-\vv)$, because vector addition is commutative (A1)\\
\phantom{6. }$=\vzero+(-\vv)$, from 5, because $\vv+\vw$ can be replaced by $\vzero$\\
\phantom{6. }$=(-\vv)+\vzero$, because vector addition is commutative (A1)\\
\phantom{6. }$=-\vv$, because $\vzero$ is the zero vector (A3).

To summarise, we proved that if $\vv+\vw=\vzero$ then $\vw=-\vv$. $\square$
\end{settleoutput}

The link from line 5 uses the hypothesis, and Settle cites it.

To use theorems of Lecture~1, Lecture~2 relies on the mechanism described in Section~\ref{sec:crash}. When a proof in Lecture~1 is complete, Settle writes a certificate for the theorem and turns the theorem into a rule. Lecture~2 calls \code{use} for the four theorems of Lecture~1 that it needs, and its steps then cite them by name, as in ``because $(-1)\vx=-\vx$ for every vector $\vx$ (Theorem~6 of Lecture~1)''. If a theorem of Lecture~1 ceased to settle, Lecture~2 would say so and end with ``It remains unsettled''.

\section{A sizeable challenge: Menger's theorem}\label{sec:menger}

In our third case study, we proved both versions of Menger's theorem in Settle, from definitions, in nine lectures totalling 3,229 checked steps. Menger's theorem~\cite{menger} is the special case of the max-flow min-cut theorem in which every capacity is~1. We chose it as a challenge for Settle because its proof is one of the most complicated proofs a student is likely to encounter in undergraduate mathematics: the statement is short, but the proof is an induction on the number of edges in which the induction hypothesis is applied to two different smaller graphs, $G/e$ and $G-e$; it quantifies over sets of vertices and over sets of paths, which makes it second-order reasoning about the graph; and it builds new paths by cutting existing ones at a separator and joining the pieces. The edge version of Menger's theorem adds a passage to the line graph.

We also chose a theorem from graph theory deliberately. Graph-theoretic proofs rely on spatial intuition: steps such as ``follow the path until it first meets $X$'', ``join the two paths at $x$'' or ``contract the edge $e$'' are evident in a picture, and textbooks rightly treat them as such. Making them explicit is a good test for a proof checker. In our development, the core of the proof, a short induction due to Göring~\cite{goring} that we describe below, takes 143 of the 3,229 checked steps; the remaining 96\% make precise the facts about paths that a picture conveys at a glance.

\subsection{Statements}

We follow the notation of Diestel~\cite{diestel}. Let $G$ be a finite graph, and let $A$ and $B$ be sets of vertices of $G$. An \emph{$A$--$B$ path} is a path that starts in $A$, ends in $B$, and has no other vertex in $A$ or in $B$; a single vertex in $A\cap B$ counts as an $A$--$B$ path of length~$0$. There are two kinds of separation and two kinds of disjointness.
\begin{itemize}
\item A set $X$ of vertices \emph{separates} $A$ from $B$ if every $A$--$B$ path has a vertex in $X$. A set $\mathcal{P}$ of $A$--$B$ paths is \emph{disjoint} if no two distinct paths in $\mathcal{P}$ have a vertex in common.
\item A set $F$ of edges \emph{edge-separates} $A$ from $B$ if every $A$--$B$ path has an edge in $F$. A set $\mathcal{P}$ of $A$--$B$ paths is \emph{edge-disjoint} if no two distinct paths in $\mathcal{P}$ have an edge in common.
\end{itemize}

Each version of Menger's theorem has an easy direction and a hard direction. The \emph{easy direction} says that there cannot be more disjoint paths than vertices in a separator:

\begin{quote}
\textbf{Easy direction, vertex version} (Theorem~1 of Menger~I). If $\mathcal{P}$ is a set of disjoint $A$--$B$ paths in $G$ and $X$ separates $A$ from $B$ in $G$, then $|\mathcal{P}| \le |X|$.

\textbf{Easy direction, edge version} (Theorem~2 of Menger~I). If $\mathcal{P}$ is a set of edge-disjoint $A$--$B$ paths in $G$ and $F$ edge-separates $A$ from $B$ in $G$, then $|\mathcal{P}| \le |F|$.
\end{quote}

The reason is the same in both versions: every path in $\mathcal{P}$ meets the separator, and, as the paths are disjoint, different paths meet it in different vertices (or edges); so choosing, for each path, one vertex (or edge) of the separator that it meets gives an injective map from $\mathcal{P}$ into the separator.

The hard direction says that this bound is attained:

\begin{quote}
\textbf{Menger's theorem, vertex version} (Theorem~4 of Menger~IX). For every finite graph $G$ and all sets $A$, $B$ of its vertices, there are a set $X$ separating $A$ from $B$ and a set $\mathcal{P}$ of disjoint $A$--$B$ paths with $|\mathcal{P}| = |X|$.

\textbf{Menger's theorem, edge version} (Theorem~5 of Menger~IX). For every finite graph $G$ and all \emph{disjoint} sets $A$, $B$ of its vertices, there are a set $F$ of edges edge-separating $A$ from $B$ and a set $\mathcal{P}$ of edge-disjoint $A$--$B$ paths with $|\mathcal{P}| = |F|$.
\end{quote}

Together with the easy direction, the vertex version says that the largest number of disjoint $A$--$B$ paths equals the smallest number of vertices separating $A$ from $B$; and the edge version says that the largest number of edge-disjoint $A$--$B$ paths equals the smallest number of edges separating $A$ from $B$. The edge version needs $A$ and $B$ to be disjoint: a vertex in $A\cap B$ is an $A$--$B$ path with no edges, and no set of edges can separate it. These are the set-to-set forms of Menger's theorem, as in Diestel~\cite{diestel}; some readers might be more familiar with the forms for two vertices $s$ and $t$, which follow from these in a standard way.

\subsection{Definitions and proof strategy}

A path is a sequence of vertices $P_0, \dots, P_\ell$, and the definition of an $A$--$B$ path in $G$ is the conjunction of seven conditions: its vertices lie in $G$, consecutive vertices are adjacent, no vertex repeats, $P_0 \in A$, $P_\ell \in B$, and the path meets $A$ only at its start and $B$ only at its end. A \emph{walk} is defined in the same way without the last three conditions, and may stay put at a vertex.

The hard direction of the vertex version follows Göring's short proof~\cite{goring}, as presented by Diestel~\cite{diestel}: induction on the number of edges, in which the induction hypothesis is applied to two graphs obtained from $G$ by means of an edge $e$: the graph $G/e$, in which $e$ is contracted to a single vertex $v_e$, and the graph $G-e$, in which $e$ is deleted. The edge version is the vertex version applied to the line graph $L(G)$. A central role is played by one lemma, proved by taking a \emph{shortest} walk with the required properties and showing that any defect would yield a shorter one:

\begin{quote}
\textbf{Lemma W4.} Every $C$--$D$ walk $W$ in $H$ contains a $C$--$D$ path in $H$, all of whose vertices lie in any set $S$ containing those of $W$.
\end{quote}

It is used to separate (Lemmas F and G, on separators of $G/e$), to join (Lemma K, which joins $A$--$X$ and $X$--$B$ paths at a separator $X$), to lift (Lemma E, which lifts disjoint paths from $G/e$ to $G$) and to pass to and from the line graph (Lemmas M and N).

\subsection{The nine lectures and their output}

\begin{table}[htbp]
\centering
\small
\caption{The nine Menger lectures, in the order in which Settle verifies them, with the number of numbered lines in the output, of checked steps (shown and hidden), and of lines of Python.}\label{tab:menger}
\begin{tabularx}{\textwidth}{@{}l>{\raggedright\arraybackslash}Xrrr@{}}
\toprule
Lecture & What it proves & Numbered & Checked & Python \\
 & & lines & steps & lines \\
\midrule
Menger I & Definitions; the easy direction of both versions & 47 & 57 & 108 \\
Menger II & Counting lemmas; a smallest separator; the base case & 130 & 244 & 362 \\
Menger III & Initial and final segments of paths & 125 & 352 & 498 \\
Menger IV & Every walk contains a path (W1--W4) & 142 & 355 & 399 \\
Menger V & Separators of $G/e$ & 75 & 182 & 223 \\
Menger VI & Joining paths at a separator & 267 & 922 & 645 \\
Menger VII & Lifting paths from $G/e$ to $G$ & 136 & 484 & 426 \\
Menger VIII & Paths and line graphs & 158 & 490 & 514 \\
Menger IX & The induction, and both versions of the theorem & 111 & 143 & 250 \\
\midrule
\textbf{Total} & & \textbf{1,191} & \textbf{3,229} & \textbf{3,425} \\
\bottomrule
\end{tabularx}
\end{table}

Settle verifies the lectures in the order of Table~\ref{tab:menger}, each relying on the certificates of earlier ones; together with the rest of our course material, everything is verified in 18 seconds. Here is a typical excerpt of Settle's output: lines 46--48 of Menger~IX, from the induction step of Göring's argument.

\begin{settleoutput}
46. From 16 and 40 it follows that $\forall Z\,(Z$ separates $A$ from $(Y\setminus\{v_e\})\cup e$ in $G-e \Rightarrow Z$ separates $A$ from $B$ in $G)$, because an $A$--$B$ path in $G$ begins with an $A$--$X$ path in $G-e$ (Lemma I of Menger lemmas).

47. Assume that $Z$ separates $A$ from $(Y\setminus\{v_e\})\cup e$ in $G-e$.

48. From 17 and 46 and 47 it follows that $k\le|Z|$, by modus ponens.
\end{settleoutput}

Exported to \LaTeX, the nine Menger lectures fill 106 pages, more than 1,191 numbered lines might suggest. The output contains the following.
\begin{itemize}
\item \textbf{Long numbered lines.} As the excerpt shows, a numbered line states its formula in full, names the lines it uses and gives its reasons. A numbered line averages about 110 characters; 137 lines exceed 200 characters, and many take several printed lines.
\item \textbf{Three kinds of numbered line.} Of the 1,191 numbered lines, 365 are assumptions, which open a proof or a block (``Assume that \dots''); 490 are conclusions of closed blocks, each restating in full the implication or the universal statement it proves; and 336 are the other steps.
\item \textbf{Unnumbered text.} Besides the numbered lines, the output contains 204 lines ``Let $x$ be arbitrary'' and 240 paragraphs of text: the introduction to each lecture, definitions, the statements of theorems, ``Proof'', summaries and remarks.
\end{itemize}
Behind these pages, Settle also checks 2,403 hidden steps, which are not printed. In all, Settle checks 3,229 steps: the 826 numbered lines that are not assumptions, and the 2,403 hidden steps. Had every step been shown, the output would have been about twice as long: with all hidden steps shown, the nine lectures fill 205 pages, with 3,579 numbered lines.

\subsection{Who checks what: the lecturer and Settle}

Checking a Settle proof is shared between two parties. The lecturer, or any reader who wants to rely on the result, checks that what Settle takes as given is right, by reading a small amount of code. Settle checks that every step follows from it. For the Menger case study, we list both parts in detail.

\paragraph{What the lecturer checks.} Five things are taken as given. Settle does not check them, so people must read them and check them.
\begin{enumerate}
\item \textbf{Settle's core}, by which we mean the Settle program itself: the files \code{settle\_essentials.py} (MEs, meta-MEs, pattern matching and the notation table), \code{settle.py} (the PE kit, the known statements, \code{prove}, \code{chain} and the output) and \code{settle\_theorems.py} (theorems, certificates and the blocks \code{suppose} and \code{let}), about 1,000 lines of Python in all. They carry out the search for premises, keep the record of which assumptions each line depends on, make the checks when a block or a proof is closed, and write the certificates. The core is the same for every lecture, so it needs to be checked only once, not lecture by lecture. A fourth file, \code{settle\_steps.py}, contains helpers used to suggest steps to Settle, and Settle checks each such step in the same way as a step typed by hand (Section~\ref{sec:crash}); in this sense, the correctness of this file is less important.
\item \textbf{The rules of logic}, in \code{pe\_kit\_logic.py} and \code{pe\_kit\_equalities.py}: the usual rules for the connectives, the quantifiers and equality, such as modus ponens and instantiating a universal statement. The arithmetic procedure of Section~\ref{sec:crash}, in \code{pe\_kit\_arith.py}, about 110 lines of Python, belongs here too. Like Settle's core, these files are the same for every lecture, so they need to be checked only once.
\item \textbf{Axioms}, stated in kit files as premise and conclusion patterns. The lecturer checks that each is true:
  \begin{itemize}
  \item facts about the natural numbers: properties of the order, $n + 1 \neq 0$, the existence of least and greatest indices with a given property, that every number is even or odd, and the principle of induction (in \code{pe\_kit\_naturals.py}, \code{pe\_kit\_graphs.py}, \code{pe\_kit\_paths.py}, \code{pe\_kit\_walks.py} and \code{pe\_kit\_lift.py});
  \item facts about finite sets: choice for a finite family, bounds on the sizes of unions and images, the existence of subsets of every smaller size, and that an injection between sets of the same size is onto (in \code{pe\_kit\_graphs.py}, \code{pe\_kit\_paths.py} and \code{pe\_kit\_joins.py});
  \item the properties that describe the graphs $G - e$, $G/e$ and $L(G)$, such as ``every edge of $G/e$ is the image under $\pi_e$ of an edge of $G$'' (in \code{pe\_kit\_paths.py}, \code{pe\_kit\_contraction.py}, \code{pe\_kit\_lift.py} and \code{pe\_kit\_line.py}). These describe the constructions; they do not build them from sets.
  \end{itemize}
Each axiom is checked once, however many of the nine lectures use it. The facts about natural numbers and finite sets are not specific to graph theory, so they can also be reused in lectures on other subjects.
\item \textbf{Definitions}: of a separator and of a family of disjoint paths (\code{pe\_kit\_graphs.py}), of a path and its vertex set (\code{pe\_kit\_paths.py}), of a walk (\code{pe\_kit\_walks.py}) and of the edge set of a path (\code{pe\_kit\_line.py}); and of the sequences built in proofs, such as initial segments and concatenations (\code{pe\_kit\_paths.py}, \code{pe\_kit\_walks.py}, \code{pe\_kit\_joins.py}, \code{pe\_kit\_lift.py} and \code{pe\_kit\_line.py}). A definition cannot be false, but it can say something other than what was meant; the lecturer checks that each means what the textbook means. As with the axioms, each definition is checked once for all nine lectures.
\item \textbf{The outputs of MEs.} Settle compares statements by their structure but prints their outputs, so the output of each statement must say what its structure means. Thus, the lecturer should check that the wording of the output of MEs corresponds correctly to their intended meaning as encoded in Settle.
\end{enumerate}
Apart from the core, all this is in kit files, about 1,100 lines of Python in all. About 320 of these lines hold the rules of logic, equality and arithmetic; the other 780, in the kit files of the Menger case study, state 73 axioms, such as facts about the order of the natural numbers, choice for a finite family, and the properties of the map $\pi_e$ from $G$ to $G/e$. They also define 28 concepts, such as a separator, a path, its vertex set $V(P)$, a union and the graph $G-e$, together with the notation for them. Reading and checking them all is perfectly feasible for the lecturer.

\paragraph{What Settle checks.} Everything else is checked by Settle and needs no checking by people.
\begin{itemize}
\item Every step of every proof follows from earlier steps by one of the rules above. There are 3,229 such steps in the Menger case study.
\item Every theorem depends on its hypotheses and on nothing else: when a proof is closed, Settle checks that no other assumption was used. The development proves 37 theorems and lemmas, from the first facts about paths to both versions of Menger's theorem.
\item A lecture uses a theorem from an earlier lecture only if that theorem is certified, and only if neither its statement, nor Settle's core, nor any kit file has changed since it was proved.
\end{itemize}

\section{Workflows: one artefact instead of two}\label{sec:workflows}

In Settle, the readable text and the checked proof are one artefact: the text is generated when checking is performed, step by step. The output text cannot drift from what was checked, and no translation step can introduce errors. The following sample workflows show why this matters.

\paragraph{Paper first, formalisation later.} A mathematician writes a paper and then formalises its proofs in a proof assistant. The formalisation is hard work, and the paper itself is not checked: it was written before the formalisation, and errors in its text can survive, because the formal proof is a separate artefact. With Settle this cannot happen, because the text is itself the output of the check: every step in it has been checked. Formalising with Settle still takes effort, as our case studies demonstrate; but the author chooses which facts are taken as given, and so has control over how much effort a particular text needs.

\paragraph{Formal proof first, text by generative AI.} An AI system writes a formal proof, a proof assistant verifies it, and generative AI then turns it into readable text. That last step is not checked, and it can corrupt the proof. In Settle the text is produced by deterministic code, and each reason is a sentence written by the author of a rule, attached to exactly the steps that rule justified. AI can still write the input, as we propose below, and the readable text then needs no separate translation.

\paragraph{A lecturer checks lectures privately.} A lecturer may check a lecture in a proof assistant, but the students see only the lecture, not the check. With Settle the checked artefact is what students receive: the web page, the \LaTeX{} notes, or Beamer slides. Students can also verify a lecture with Settle themselves, change a step, and see Settle answer ``I cannot prove that \dots''.

\paragraph{AI writes, people check the rules, Settle checks the proofs.} We conjecture that it is good practice to rely on AI when writing large amounts of Settle input code. The division of labour suits the strengths of each party. The PEs are few and short, so people can read and check them by hand; the proofs are long, but Settle checks every step. An error that an AI makes in a proof cannot pass unnoticed: the step fails, and Settle says ``I cannot prove that \dots''. Only an error in a PE, or in Settle's own code, could pass, and these are exactly the parts that people check. The Menger development was produced this way: an AI assistant wrote most of its Settle input code under the author's direction, Settle checked every step, and the rules on which it rests, listed in Section~\ref{sec:menger}, were inspected by the author. The work proceeded top down. We first proved the hard direction from fourteen lemmas, stated as Settle theorems but not yet proved; Settle marked the lecture as unsettled and listed the open lemmas. Each lemma was then proved in another lecture, and the list shrank until the lectures settled.

\section{Related work}\label{sec:related}

Settle owes much to the general-purpose proof assistants, whose achievements have changed what mathematicians can expect of a computer. Coq was used to check the four colour theorem~\cite{gonthier4ct} and the Feit--Thompson odd order theorem~\cite{gonthieroddorder}; HOL Light and Isabelle carried the formal proof of the Kepler conjecture~\cite{hales}; and Lean, with its library mathlib~\cite{mathlib}, verified the main theorem of liquid vector spaces of Clausen and Scholze, completing the Liquid Tensor Experiment in 2022~\cite{lte}. These projects showed that mathematics of any depth can be checked by a computer, and some of them, such as the Liquid Tensor Experiment, paired a formal proof with a text written for people. Their example inspired Settle. Settle does not compete with these systems; it brings their central idea, that every step must follow by a stated rule, to the scale of a single lecture or a lecture course, where the text that people read is itself the output of the check.

Menger's theorem has been formalised before in general-purpose proof assistants. Dittmann formalised it for directed and undirected graphs in Isabelle/HOL, in the Archive of Formal Proofs~\cite{dittmann}. Doczkal gave a formal proof in Coq following Göring's short proof~\cite{doczkal}, as we do, and derived Hall's and Kőnig's theorems from it. In Lean, Beffara proved it in Lean~3~\cite{beffara}. As of early 2026 it was not part of mathlib, Lean's main library~\cite{mathlib,zulip}; in October 2026 its vertex and edge forms were formalised in TauCeti, a Lean library built on mathlib whose code is written and reviewed largely by AI agents, following roadmaps written by people~\cite{tauceti}.

These systems rest on a small logical kernel and large libraries, and they offer powerful automation; a proof in them is trusted because every step reduces to the kernel, and formalisations in them are usually written for a library, as general, reusable statements. Settle makes the opposite trade. Its rules are written by the user in Python and are trusted as written; in return, a lecturer can introduce a new notion and its rules in a few lines of Python, and the output is a readable proof with a reason for every step. A Settle proof is written to be read, as a lecture. Settle is a tool for presenting proofs, with the guarantee that every step follows from explicitly stated rules, and with the rules themselves open to inspection.

The idea that a formal proof should read like an informal one goes back at least to the Mizar system, whose proof language is designed to resemble mathematical prose. Settle pursues readability differently: the input is a program, and the readable text is its output. A related difference concerns what a proof consists of. In the tactic style common in Lean and Coq, a proof is a sequence of tactics, that is, of rules applied; the statements they produce appear in the interactive display of goals, but not in the proof itself unless the author states them explicitly. A Settle proof is the other way round: both its input and its output are sequences of statements, and Settle finds the rules. We find this closer to usual mathematical text, and easier to read. Declarative proof languages, such as Mizar and Isabelle's Isar, share this view and are closest to Settle in this respect.

Proof assistants are increasingly used in teaching university mathematics, mostly in courses that introduce students to proof. Waterproof, an educational environment built on Coq, has been used in the first-year course Analysis~1 at Eindhoven University of Technology since 2019~\cite{waterproof}. Verbose Lean lets students write Lean proofs in a controlled natural language, so that what they learn carries over to proofs on paper~\cite{massot}. Macbeth's \emph{The Mechanics of Proof} pairs an introduction-to-proof course with Lean~\cite{macbeth}, and Lurch is a word processor that checks the steps of students' proofs~\cite{lurch}. Studies of such courses have examined how students write proofs with a proof assistant and how they perceive it~\cite{thoma,iannone}. In all these tools, students write the formal proofs, and the aim is to teach them how to write proofs. Whereas Settle can be used in this way, to teach writing formal proofs, the main use of Settle we envisage is different: the lecturer writes a checked lecture, and the students read it. Settle is new and has not yet been used in teaching; we report it now so that others can try it, and we leave the evaluation of its use in the classroom to future work.

\section*{Code availability}

{\sloppy The code of Settle, the kit files, and all lectures discussed here, including the nine Menger lectures, are available at \url{https://github.com/windswept-coder/settle} and archived at Zenodo, doi:\href{https://doi.org/10.5281/zenodo.24785762}{10.5281/zenodo.24785762}. The lectures require Python 3.8 or later and no other software; the file \code{README} states the order in which to verify them with Settle.\par}

\section*{Declaration on the use of AI}

In line with the practice proposed in Section~\ref{sec:workflows}, much of the Settle input code for the case studies, and part of Settle itself, was written by Claude, an AI assistant developed by Anthropic (model Claude Opus 5.5), under the direction of the author, who designed Settle and its first version. Every step of every proof was checked by Settle. The author has inspected Settle's core and the kit files, on which the proofs rest. The manuscript was drafted with the same assistant and revised by the author, who takes responsibility for its content.



\begin{thebibliography}{99}

\bibitem{diestel}
R.~Diestel. \emph{Graph Theory}. Graduate Texts in Mathematics 173, Springer, 5th edition, 2017.

\bibitem{dittmann}
C.~Dittmann. Menger's Theorem. \emph{Archive of Formal Proofs}, February 2017.
\url{https://isa-afp.org/entries/Menger.html}

\bibitem{doczkal}
C.~Doczkal. Short proof of Menger's Theorem in Coq (Proof Pearl). HAL preprint hal-02086931, 2019.
\url{https://core.ac.uk/download/195815861.pdf}

\bibitem{goring}
F.~Göring. Short proof of Menger's theorem. \emph{Discrete Mathematics} 219 (2000), 295--296. doi:10.1016/S0012-365X(00)00088-1.

\bibitem{menger}
K.~Menger. Zur allgemeinen Kurventheorie. \emph{Fundamenta Mathematicae} 10 (1927), 96--115.

\bibitem{peters}
T.~Peters. PEP 20 -- The Zen of Python. Python Enhancement Proposals, 2004.
\url{https://peps.python.org/pep-0020/}

\bibitem{beffara}
V.~Beffara. Graph theory in Lean 3.
\url{https://github.com/vbeffara/lean/tree/main/src/graph_theory}

\bibitem{mathlib}
The mathlib Community. The Lean mathematical library. In \emph{Proceedings of the 9th ACM SIGPLAN International Conference on Certified Programs and Proofs (CPP 2020)}. arXiv:1910.09336.

\bibitem{tauceti}
TauCeti Project. Menger's theorem for vertex-disjoint paths in simple graphs, pull request 22086, merged October 2026; Menger's theorem for edge-disjoint paths in multigraphs, pull request 22814.
\url{https://github.com/TauCetiProject/TauCeti/pull/22086}

\bibitem{zulip}
Lean Zulip chat archive, topic ``Menger's theorem'', January 2026.
\url{https://leanprover-community.github.io/archive/stream/113489-new-members/topic/Menger's.20theorem.html}

\bibitem{gonthier4ct}
G.~Gonthier. Formal proof---the four-color theorem. \emph{Notices of the American Mathematical Society} 55 (2008), 1382--1393.

\bibitem{gonthieroddorder}
G.~Gonthier et al. A machine-checked proof of the odd order theorem. In \emph{Interactive Theorem Proving (ITP 2013)}, Lecture Notes in Computer Science 7998, Springer, 2013, 163--179.

\bibitem{hales}
T.~Hales et al. A formal proof of the Kepler conjecture. \emph{Forum of Mathematics, Pi} 5 (2017), e2.

\bibitem{lte}
The Lean Community. Completion of the Liquid Tensor Experiment. July 2022.
\url{https://leanprover-community.github.io/blog/posts/lte-final}

\bibitem{waterproof}
J.~Wemmenhove, T.~Beurkens, S.~McCarren, J.~Moraal, D.~Tuin and J.~Portegies. Waterproof: educational software for learning how to write mathematical proofs. arXiv:2211.13513, 2022.

\bibitem{massot}
P.~Massot. Teaching mathematics using Lean and controlled natural language. In \emph{15th International Conference on Interactive Theorem Proving (ITP 2024)}, LIPIcs 309, 27:1--27:19. doi:10.4230/LIPIcs.ITP.2024.27.

\bibitem{macbeth}
H.~Macbeth. \emph{The Mechanics of Proof}. Online textbook for Math 2001, Fordham University.
\url{https://hrmacbeth.github.io/math2001}

\bibitem{lurch}
N.~Carter and K.~G.~Monks. From formal to expository: using the proof-checking word processor Lurch to teach proof writing. In \emph{Beyond Lecture: Resources and Pedagogical Techniques for Enhancing the Teaching of Proof-Writing Across the Curriculum}, Mathematical Association of America, 2015.

\bibitem{thoma}
A.~Thoma and P.~Iannone. Learning about proof with the theorem prover LEAN: the abundant numbers task. \emph{International Journal of Research in Undergraduate Mathematics Education} 8 (2022), 64--93.

\bibitem{iannone}
P.~Iannone and A.~Thoma. Interactive theorem provers for university mathematics: an exploratory study of students' perceptions. \emph{International Journal of Mathematical Education in Science and Technology}, 2023.

\end{thebibliography}
\end{document}